%% file: article.tex
\documentclass[hidelinks,onefignum,onetabnum]{siamart251216}

\input{shared}
\input{acommands}

\ifpdf
\hypersetup{
  pdftitle={GPU-friendly aggressive coarsening for classical Algebraic Multigrid},
  pdfauthor={A. Alsalti-Baldellou and C. Janna}
}
\fi

\begin{document}

\maketitle

\begin{abstract}
When the system matrix changes at every time step, as in multiphase flow simulations, Algebraic Multigrid (AMG) setup, rather than the solve, dominates the runtime.
Aggressive coarsening reduces reconstruction costs by producing a lighter hierarchy, but its longer interpolation distances degrade accuracy.
We present a robust, GPU-friendly aggressive coarsening framework for classical AMG, implemented in the Chronos library.
Our main contribution is the Labelled Modified Independent Set (LMIS), which extends Parallel Modified Independent Set (PMIS) coarsening with labels and a distance-2 test.
LMIS provably terminates and bounds the distance between fine and coarse points, with a single depth-1 halo exchange per round and no sparse matrix-matrix multiplications.
We pair it with Chronos' energy-minimising long-range interpolation, which provides accurate yet sparse prolongations computed through algebraic operations that map efficiently onto GPUs.
Numerical experiments on multiphase flow and biomedical problems show that a single aggressive level shortens setup time by up to 47\% and makes the overall solution up to $1.7\times$ faster, with up to $1.7\times$ lower peak GPU memory usage and iterations that are practically independent of the density ratio and mesh size.
\end{abstract}



\section{Introduction}\label{sec:intro}
\input{1_Intro}

\section{The classical AMG in Chronos}\label{sec:amg}
\input{2_Classical_AMG}

\section{Aggressive coarsening framework}\label{sec:aggcoar}
\input{3_AggrCoar}

\section{Numerical results}\label{sec:numres}
\input{4_NumRes}

\section{Conclusions}\label{sec:concl}
\input{5_Concl}

\section*{Acknowledgements}

The authors gratefully acknowledge the CNR-IAC for providing access to the AMELIA cluster, as well as Dr.~Edo Frederix and Victor Habiyaremye from NRG PALLAS for their support with Briscola and for providing the multiphase flow problems.

\bibliographystyle{siamplain}
\bibliography{library}
\end{document}

%% file: shared.tex
\usepackage{lipsum}
\usepackage{amsfonts}
\usepackage{graphicx}
\usepackage{epstopdf}
\usepackage{algorithm}
\usepackage{algorithmicx}
\usepackage[dvipsnames]{xcolor}
\usepackage{algpseudocode}
\usepackage{enumerate}
\ifpdf
  \DeclareGraphicsExtensions{.eps,.pdf,.png,.jpg}
\else
  \DeclareGraphicsExtensions{.eps}
\fi

\newsiamremark{remark}{Remark}
\newsiamremark{hypothesis}{Hypothesis}
\crefname{hypothesis}{Hypothesis}{Hypotheses}
\newsiamthm{claim}{Claim}
\newsiamremark{fact}{Fact}
\crefname{fact}{Fact}{Facts}

\headers{GPU-friendly aggressive coarsening for AMG}{A.~Alsalti-Baldellou and C.~Janna}

\title{GPU-friendly aggressive coarsening for classical Algebraic Multigrid\thanks{
\funding{A.A.B. was financially supported by the EU's Horizon Europe programme under the Marie Sk\l odowska‑Curie grant agreement No.~101208388.
Views and opinions expressed are however those of the authors only and do not necessarily reflect those of the European Union or the European Research Executive Agency. Neither the European Union nor the granting authority can be held responsible for them.}}}

\author{\`Adel Alsalti-Baldellou\thanks{Department of Civil, Environmental and Architectural Engineering, University of Padova, Via Francesco Marzolo, 9, 35131 Padova PD, Italy
(\email{adel.alsaltibaldellou@unipd.it}, \email{carlo.janna@unipd.it}).}
\and Carlo Janna\footnotemark[2] \thanks{M$^3$E S.r.l., Via Niccol\`o Tommaseo, 74B, 35131 Padova PD, Italy.}}

\usepackage{amsopn}
\DeclareMathOperator{\diag}{diag}
\DeclareMathOperator{\nnz}{nnz}
\DeclareMathOperator{\argmin}{argmin}


%% file: acommands.tex
\usepackage{amssymb,amsmath,mathtools}

\usepackage{layouts}
\usepackage{subcaption}
\usepackage{float}
\usepackage{multirow}

\usepackage{xcolor}
\usepackage[normalem]{ulem}
\usepackage[export]{adjustbox}
\usepackage{xspace}
\usepackage{cleveref}
\usepackage{xfrac}

\usepackage{tabularx,booktabs}
\newcolumntype{Y}{>{\centering\arraybackslash}X}
\newcolumntype{C}[1]{>{\centering\arraybackslash}m{#1}}
\usepackage{tabularx}

\DeclareMathOperator{\range}{range}
\DeclareMathOperator{\tr}{tr}
\def\R{\mathbb{R}}

\def\Id{\mathbb{I}}

\def\C{C}

\newcommand{\dotcup}{\ensuremath{\mathaccent\cdot\cup\;}}

\graphicspath{{figs/}}

\usepackage{ifthen}

\newboolean{xbown}
\setboolean{xbown}{true}
\newcommand{\xown}{\ifthenelse{\boolean{xbown}}{\emph{own}\setboolean{xbown}{false}}{own}}
\newboolean{xbouter}
\setboolean{xbouter}{true}
\newcommand{\xouter}{\ifthenelse{\boolean{xbouter}}{\emph{outer}\setboolean{xbouter}{false}}{outer}}
\newboolean{xbinner}
\setboolean{xbinner}{true}
\newcommand{\xinner}{\ifthenelse{\boolean{xbinner}}{\emph{inner}\setboolean{xbinner}{false}}{inner}}
\newboolean{xbinterface}
\setboolean{xbinterface}{true}
\newcommand{\xinterface}{\ifthenelse{\boolean{xbinterface}}{\emph{interface}\setboolean{xbinterface}{false}}{interface}}
\newboolean{xbhalo}
\setboolean{xbhalo}{true}
\newcommand{\xhalo}{\ifthenelse{\boolean{xbhalo}}{\emph{halo}\setboolean{xbhalo}{false}}{halo}}
\newboolean{xbhost}
\setboolean{xbhost}{true}
\newcommand{\xhost}{\ifthenelse{\boolean{xbhost}}{\emph{host}\setboolean{xbhost}{false}}{host}}
\newcommand{\xhosts}{\ifthenelse{\boolean{xbhost}}{\emph{hosts}\setboolean{xbhost}{false}}{hosts}}
\newboolean{xbaccelerator}
\setboolean{xbaccelerator}{true}
\newcommand{\xaccelerator}{\ifthenelse{\boolean{xbaccelerator}}{\emph{accelerator}\setboolean{xbaccelerator}{false}}{accelerator}}
\newcommand{\xaccelerators}{\ifthenelse{\boolean{xbaccelerator}}{\emph{accelerators}\setboolean{xbaccelerator}{false}}{accelerators}}
\newboolean{xbsubvector}
\setboolean{xbsubvector}{true}
\newcommand{\xsubvector}{\ifthenelse{\boolean{xbsubvector}}{\emph{subvector}\setboolean{xbsubvector}{false}}{subvector}}
\newcommand{\xsubvectors}{\ifthenelse{\boolean{xbsubvector}}{\emph{subvectors}\setboolean{xbsubvector}{false}}{subvectors}}
\newboolean{xbsubmatrix}
\setboolean{xbsubmatrix}{true}
\newcommand{\xsubmatrix}{\ifthenelse{\boolean{xbsubmatrix}}{\emph{submatrix}\setboolean{xbsubmatrix}{false}}{submatrix}}
\newcommand{\xsubmatrices}{\ifthenelse{\boolean{xbsubmatrix}}{\emph{submatrices}\setboolean{xbsubmatrix}{false}}{submatrices}}
\newboolean{xbdevice}
\setboolean{xbdevice}{true}
\newcommand{\xdevice}{\ifthenelse{\boolean{xbdevice}}{\emph{device}\setboolean{xbdevice}{false}}{device}}
\newcommand{\xdevices}{\ifthenelse{\boolean{xbdevice}}{\emph{devices}\setboolean{xbdevice}{false}}{devices}}

\newboolean{xbcfd}
\setboolean{xbcfd}{true}
\newcommand{\xcfd}{\ifthenelse{\boolean{xbcfd}}{{computational fluid dynamics (CFD)}\setboolean{xbcfd}{false}}{CFD}}
\newboolean{xbdns}
\setboolean{xbdns}{true}
\newcommand{\xdns}{\ifthenelse{\boolean{xbdns}}{{direct numerical simulation (DNS)}\setboolean{xbdns}{false}}{DNS}}
\newboolean{xbles}
\setboolean{xbles}{true}
\newcommand{\xles}{\ifthenelse{\boolean{xbles}}{{large-eddy simulation (LES)}\setboolean{xbles}{false}}{LES}}
\newboolean{xbcfl}
\setboolean{xbcfl}{true}
\newcommand{\xcfl}{\ifthenelse{\boolean{xbcfl}}{{Courant-Friedrichs-Lewy (CFL) condition}\setboolean{xbcfl}{false}}{CFL condition}}
\newboolean{xbisl}
\setboolean{xbisl}{true}
\newcommand{\xisl}{\ifthenelse{\boolean{xbisl}}{{iterative stencil loops (ISL)}\setboolean{xbisl}{false}}{ISL}}
\newboolean{xbslae}
\setboolean{xbslae}{true}
\newcommand{\xslae}{\ifthenelse{\boolean{xbslae}}{{systems of linear algebra equations (SLAE)}\setboolean{xbslae}{false}}{SLAE}}
\newboolean{xbpde}
\setboolean{xbpde}{true}
\newcommand{\xpde}{\ifthenelse{\boolean{xbpde}}{{partial differential equation (PDE)}\setboolean{xbpde}{false}}{PDE}}
\newcommand{\xpdes}{\ifthenelse{\boolean{xbpde}}{{partial differential equations (PDEs)}\setboolean{xbpde}{false}}{PDEs}}
\newboolean{xbrhs}
\setboolean{xbrhs}{true}
\newcommand{\xrhs}{\ifthenelse{\boolean{xbrhs}}{{right-hand side (RHS)}\setboolean{xbrhs}{false}}{RHS}}
\newcommand{\xrhss}{\ifthenelse{\boolean{xbrhs}}{{right-hand sides (RHSs)}\setboolean{xbrhs}{false}}{RHSs}}
\newboolean{xbcg}
\setboolean{xbcg}{true}
\newcommand{\xcg}{\ifthenelse{\boolean{xbcg}}{{conjugate gradient (CG)}\setboolean{xbcg}{false}}{CG}}
\newboolean{xbspd}
\setboolean{xbspd}{true}
\newcommand{\xspd}{\ifthenelse{\boolean{xbspd}}{{symmetric positive-definite (SPD)}\setboolean{xbspd}{false}}{SPD}}
\newboolean{xbhpc}
\setboolean{xbhpc}{true}
\newcommand{\xhpc}{\ifthenelse{\boolean{xbhpc}}{{high-performance computing (HPC)}\setboolean{xbhpc}{false}}{HPC}}
\newboolean{xbai}
\setboolean{xbai}{true}
\newcommand{\xai}{\ifthenelse{\boolean{xbai}}{{arithmetic intensity (AI)}\setboolean{xbai}{false}}{AI}}
\newboolean{xbcsr}
\setboolean{xbcsr}{true}
\newcommand{\xcsr}{\ifthenelse{\boolean{xbcsr}}{{compressed sparse row (CSR)}\setboolean{xbcsr}{false}}{CSR}}
\newboolean{xbflop}
\setboolean{xbflop}{false}
\newcommand{\xflop}{\ifthenelse{\boolean{xbflop}}{{floating-point operations (FLOP)}\setboolean{xbflop}{false}}{flop}}
\newcommand{\xflops}{\ifthenelse{\boolean{xbflop}}{{floating-point operations per second (FLOPS)}\setboolean{xbflop}{false}}{flop/s}}
\newcommand{\xgflop}{\ifthenelse{\boolean{xbflop}}{{giga floating-point operations (GFLOP)}\setboolean{xbflop}{false}}{Gflop}}
\newcommand{\xgflops}{\ifthenelse{\boolean{xbflop}}{{giga floating-point operations per second (GFLOPS)}\setboolean{xbflop}{false}}{Gflop/s}}
\newcommand{\xtflop}{\ifthenelse{\boolean{xbflop}}{{tera floating-point operations (TFLOP)}\setboolean{xbflop}{false}}{Tflop}}
\newcommand{\xtflops}{\ifthenelse{\boolean{xbflop}}{{tera floating-point operations per second (TFLOPS)}\setboolean{xbflop}{false}}{Tflop/s}}
\newcommand{\xpflop}{\ifthenelse{\boolean{xbflop}}{{peta floating-point operations (PFLOP)}\setboolean{xbflop}{false}}{Pflop}}
\newcommand{\xpflops}{\ifthenelse{\boolean{xbflop}}{{peta floating-point operations per second (PFLOPS)}\setboolean{xbflop}{false}}{Pflop/s}}
\newboolean{xbcpu}
\setboolean{xbcpu}{true}
\newcommand{\xcpu}{\ifthenelse{\boolean{xbcpu}}{{central processing unit (CPU)}\setboolean{xbcpu}{false}}{CPU}}
\newcommand{\xcpus}{\ifthenelse{\boolean{xbcpu}}{{central processing units (CPUs)}\setboolean{xbcpu}{false}}{CPUs}}
\newboolean{xbgpu}
\setboolean{xbgpu}{true}
\newcommand{\xgpu}{\ifthenelse{\boolean{xbgpu}}{{graphics processing unit (GPU)}\setboolean{xbgpu}{false}}{GPU}}
\newcommand{\xgpus}{\ifthenelse{\boolean{xbgpu}}{{graphics processing units (GPUs)}\setboolean{xbgpu}{false}}{GPUs}}
\newboolean{xbnuma}
\setboolean{xbnuma}{true}
\newcommand{\xnuma}{\ifthenelse{\boolean{xbnuma}}{{non-uniform memory access (NUMA)}\setboolean{xbnuma}{false}}{NUMA}}
\newboolean{xbdm}
\setboolean{xbdm}{true}
\newcommand{\xdm}{\ifthenelse{\boolean{xbdm}}{{distributed-memory (DM)}\setboolean{xbdm}{false}}{DM}}
\newboolean{xbsm}
\setboolean{xbsm}{true}
\newcommand{\xsm}{\ifthenelse{\boolean{xbsm}}{{shared-memory (SM)}\setboolean{xbsm}{false}}{SM}}
\newboolean{xbmimd}
\setboolean{xbmimd}{true}
\newcommand{\xmimd}{\ifthenelse{\boolean{xbmimd}}{{multiple instruction, multiple data (MIMD)}\setboolean{xbmimd}{false}}{MIMD}}
\newboolean{xbsimd}
\setboolean{xbsimd}{true}
\newcommand{\xsimd}{\ifthenelse{\boolean{xbsimd}}{{simple instruction, multiple data (SIMD)}\setboolean{xbsimd}{false}}{SIMD}}
\newboolean{xbsp}
\setboolean{xbsp}{true}
\newcommand{\xsp}{\ifthenelse{\boolean{xbsp}}{{stream processing (SP)}\setboolean{xbsp}{false}}{SP}}
\newboolean{xbmpi}
\setboolean{xbmpi}{true}
\newcommand{\xmpi}{\ifthenelse{\boolean{xbmpi}}{{Message Passing Interface (MPI)}\setboolean{xbmpi}{false}}{MPI}}
\newboolean{xbblas}
\setboolean{xbblas}{true}
\newcommand{\xblas}{\ifthenelse{\boolean{xbblas}}{{basic linear algebra subprograms (BLAS)}\setboolean{xbblas}{false}}{BLAS}}
\newboolean{xbspgemm}
\setboolean{xbspgemm}{true}
\newcommand{\xspgemm}{\ifthenelse{\boolean{xbspgemm}}{{sparse general matrix-matrix multiplication (\texttt{SpGEMM})}\setboolean{xbspgemm}{false}}{\texttt{SpGEMM}}}
\setboolean{xbspgemm}{true}
\newcommand{\xspgemms}{\ifthenelse{\boolean{xbspgemm}}{{sparse general matrix-matrix multiplications (\texttt{SpGEMM}s)}\setboolean{xbspgemm}{false}}{\texttt{SpGEMM}s}}
\newboolean{xbspmm}
\setboolean{xbspmm}{true}
\newcommand{\xspmm}{\ifthenelse{\boolean{xbspmm}}{{sparse matrix-matrix product (\texttt{SpMM})}\setboolean{xbspmm}{false}}{\texttt{SpMM}}}
\newboolean{xbspmv}
\setboolean{xbspmv}{true}
\newcommand{\xspmv}{\ifthenelse{\boolean{xbspmv}}{{sparse matrix-vector product (\texttt{SpMV})}\setboolean{xbspmv}{false}}{\texttt{SpMV}}}
\newcommand{\xspmvs}{\ifthenelse{\boolean{xbspmv}}{{sparse matrix-vector products (\texttt{SpMV}s)}\setboolean{xbspmv}{false}}{\texttt{SpMV}s}}
\newboolean{xbaxpy}
\setboolean{xbaxpy}{true}
\newcommand{\xaxpy}{\ifthenelse{\boolean{xbaxpy}}{{linear combination of vectors (\texttt{axpy})}\setboolean{xbaxpy}{false}}{\texttt{axpy}}}
\newboolean{xbaxty}
\setboolean{xbaxty}{true}
\newcommand{\xaxty}{\ifthenelse{\boolean{xbaxty}}{{element-wise product of vectors (\texttt{axty})}\setboolean{xbaxty}{false}}{\texttt{axty}}}
\newboolean{xbkbin}
\setboolean{xbkbin}{true}
\newcommand{\xkbin}{\ifthenelse{\boolean{xbkbin}}{{generalized binary operator (\texttt{kbin})}\setboolean{xbkbin}{false}}{\texttt{kbin}}}
\newboolean{xbdot}
\setboolean{xbdot}{true}
\newcommand{\xdot}{\ifthenelse{\boolean{xbdot}}{{dot product (\texttt{dot})}\setboolean{xbdot}{false}}{\texttt{dot}}}
\newboolean{xbkred}
\setboolean{xbkred}{true}
\newcommand{\xkred}{\ifthenelse{\boolean{xbkred}}{{generalized reduction operator (\texttt{kred})}\setboolean{xbkred}{false}}{\texttt{kred}}}
\newboolean{xbhpcs}
\setboolean{xbhpcs}{true}
\newcommand{\xhpcs}{\ifthenelse{\boolean{xbhpcs}}{{hierarchical parallel code for high-performance computing (HPC\textsuperscript{2})}\setboolean{xbhpcs}{false}}{HPC\textsuperscript{2}}}

\newboolean{xbpcg}
\setboolean{xbpcg}{true}
\newcommand{\xpcg}{\ifthenelse{\boolean{xbpcg}}{{Preconditioned Conjugate Gradient (PCG)}\setboolean{xbpcg}{false}}{PCG}}
\newboolean{xbamg}
\setboolean{xbamg}{true}
\newcommand{\xamg}{\ifthenelse{\boolean{xbamg}}{{Algebraic Multigrid (AMG)}\setboolean{xbamg}{false}}{AMG}}
\newboolean{xblrcamg}
\setboolean{xblrcamg}{false}
\newcommand{\xlrcamg}{\ifthenelse{\boolean{xblrcamg}}{{Low-Rank Corrected \xamg~(LRCAMG($k$))}\setboolean{xblrcamg}{false}}{LRCAMG($k$)}}
\newboolean{xbfsai}
\setboolean{xbfsai}{true}
\newcommand{\xfsai}{\ifthenelse{\boolean{xbfsai}}{{Factored Sparse Approximate Inverse (FSAI)}\setboolean{xbfsai}{false}}{FSAI}}
\newboolean{xbafsai}
\setboolean{xbafsai}{true}
\newcommand{\xafsai}{\ifthenelse{\boolean{xbafsai}}{{adaptive-pattern Factored Sparse Approximate Inverse (aFSAI)}\setboolean{xbafsai}{false}}{aFSAI}}
\newboolean{xblrcfsai}
\setboolean{xblrcfsai}{false}
\newcommand{\xlrcfsai}{\ifthenelse{\boolean{xblrcfsai}}{{Low-Rank Corrected \xfsai~(LRCFSAI($k$))}\setboolean{xblrcfsai}{false}}{LRCFSAI($k$)}}
\newboolean{xbdd}
\setboolean{xbdd}{true}
\newcommand{\xdd}{\ifthenelse{\boolean{xbdd}}{{Domain Decomposition (DD)}\setboolean{xbdd}{false}}{DD}}
\newboolean{xbmis}
\setboolean{xbmis}{true}
\newcommand{\xmis}{\ifthenelse{\boolean{xbmis}}{{Maximal Independent Set (MIS)}\setboolean{xbmis}{false}}{MIS}}
\newboolean{xblmis}
\setboolean{xblmis}{true}
\newcommand{\xlmis}{\ifthenelse{\boolean{xblmis}}{{Labelled Modified Independent Set (LMIS)}\setboolean{xblmis}{false}}{LMIS}}
\newboolean{xbdpls}
\setboolean{xbdpls}{true}
\newcommand{\xdpls}{\ifthenelse{\boolean{xbdpls}}{{Dynamic Pattern Least Squares (DPLS)}\setboolean{xbdpls}{false}}{DPLS}}

%% file: 1_Intro.tex
Computational science and engineering applications are generally governed by \xpdes{}, whose discretisation often yields large, sparse linear systems with \xspd{} coefficient matrices,
$$Ax=b.$$
Their solution is usually the most computationally intensive part of scientific simulation codes, and the design and implementation of robust and efficient solvers are far from straightforward due to the interplay of numerical and hardware challenges.

For decades, the most scalable approaches have relied on iterative methods based on Krylov subspaces~\cite{Saa03}, whose
implementation is simple and easily parallelisable, requiring only basic
linear algebra operations.
However, iterative linear solvers must be properly preconditioned to be
effective~\cite{Ben02}.

Despite the existence of many single-level preconditioners, regardless of their specific features, none is {\em optimal}: as mesh resolution increases, problems become more ill-conditioned, requiring more iterations to achieve the same accuracy, therefore limiting scalability.
Multilevel preconditioners such as Geometric Multigrid (GMG) and \xamg~\cite{Stuben2001,XuZik17} overcome this by combining the ``smoothing'' properties of single-level methods with the robustness of direct solvers, thereby assembling a hierarchy of grids and exploiting the fact that smooth error becomes less smooth after coarsening.
Specifically, a single-level preconditioner smooths the error at each level, and a direct solver removes the remaining low-frequency components at the coarsest one.
To ensure an effective interplay between smoother and coarse-grid correction, the transfer operators used to jump between levels must preserve the near-null space of the coefficient matrix $A$.
When done accurately, multigrid preconditioners provide convergence rates that are independent of (or mildly dependent on) the grid size.

GMG offers several attractive features, most notably its cheaper construction and memory costs. Rediscretising the problem on successively coarser meshes naturally enables highly efficient, matrix-free implementations \cite{Tro01}. However, it struggles with anisotropies and high coefficient contrasts, requiring ad hoc strategies.
Furthermore, it is not directly applicable to complex unstructured meshes, and linking it to external simulation codes requires intrusive interfaces.
Conversely, AMG can be readily deployed as a ``black box'', as its construction relies solely on algebraic information about the coefficient matrix.
This makes it naturally adapt to complex geometries and accommodate potential anisotropies, common, for instance, in multiphase and geophysical flow simulations.

This work focuses on AMG for its versatility, which, however, comes at the cost of significant computational and memory overheads.
Indeed, at each level, all its components need to be assembled, including the smoother, coarse space, restriction, prolongation and the next level's coefficient matrix.
Furthermore, efficient implementations require algorithms not only robust but also amenable to modern hardware.
In this sense, parallel performance is increasingly challenging nowadays, as energy-efficiency constraints have led supercomputers to rely on massively parallel accelerators, primarily \xgpus, which offer superior performance-per-watt compared to \xcpus.

\xgpus~achieve this through the Single Instruction, Multiple Threads (SIMT) execution model, where large groups of threads execute the same instruction concurrently.
SIMT is highly efficient for regular, uniform workloads.
However, conditional branching (where threads within the same group follow divergent execution paths) reduces effective parallelism and severely degrades performance, thus requiring fine-grained parallelism to reach their full potential.
Additionally, as the current \xhpc~landscape spans multiple vendors, programming frameworks and hardware characteristics, cross-platform portability has become a critical concern~\cite{petsc-gpu}.

A robust way to address both challenges simultaneously is to recast legacy \xcpu{} algorithms as sequences of embarrassingly parallel sparse linear algebra kernels, for which optimised, vendor-specific implementations are widely available~\cite{cusparse,rocsparse,onemkl,sslii}.
This is the idea behind interpolations that replace conditional, hard-to-parallelise formulas with a sequence of \xspgemms~\cite{Li2021}.

Beyond thread-level parallelism, GPU memory is significantly faster than CPU random-access memory but more limited in capacity, thereby promoting memory-saving strategies such as mixed precision \cite{TsaiBeamsAnzt2023} and iterative refinement~\cite{Carson2018}.
In this regard, aggressive coarsening~\cite{Stuben2001} is particularly attractive for AMG: by allowing larger coarsening ratios, it reduces both the memory footprint and the costs of construction and application.
The more aggressive, the fewer levels in the multigrid hierarchy, but the potentially worse accuracy and, therefore, slower convergence.
To compensate, the prolongation operator requires accurate long-range interpolations~\cite{Yang2010}.

This work proposes a novel GPU-friendly aggressive coarsening framework for classical AMG.
Implemented in the Chronos library~\cite{IsoFriSpiJan21}, it builds on previous AMG reduction strategies for \xcfd~\cite{AAB24sisc} and structural and geophysical problems~\cite{AAB24cmame} with spatial symmetries or localised non-linearities, as they confirmed that combining \xdpls~\cite{PalFraJan19} interpolations with Energy Minimisation (EMIN)~\cite{JanFraSchOls23} yields prolongations that are both robustly accurate and sparse.
In those strategies, however, the coarse unknowns at the aggressively coarsened level were dictated by the problem structure.
Here, we extend this approach to a general classical AMG setting through the main contribution of this work: a new coarse node selection called the \xlmis.
Besides marking each node as coarse or fine, as classical AMG does, LMIS labels fine nodes by their distance from a coarse node, enabling far more aggressive coarsening while keeping the interpolation distance bounded.
As in Luby's algorithm~\cite{Luby1986}, decisions follow local information, and LMIS requires only a single depth-1 halo exchange per round and no \xspgemm.
Furthermore, DPLS+EMIN prolongations are constructed using a fixed-pattern variant of \xspgemm, making the entire framework particularly well suited to GPU execution.

Numerical experiments on multiphase flow and biomedical problems show that the novel aggressive coarsening yields much lighter hierarchies, which significantly accelerate the overall solution and reduce the memory footprint, with the iterations remaining practically insensitive to the density ratio and mesh refinement, and all benefits holding at scale, on up to 64 \xgpus.

The remainder of this paper is organised as follows.
\Cref{sec:amg} describes the main components of the classical AMG in the Chronos library.
\Cref{sec:aggcoar} describes the novel aggressive coarsening framework, and \cref{sec:numres} assesses its performance through real-world numerical experiments.
Finally, \cref{sec:concl} draws some concluding remarks.

%% file: 2_Classical_AMG.tex
The basic steps required to compute and apply a generic AMG are schematically presented in \cref{alg:cptAMG,alg:applyAMG}, respectively.
Regardless of the specific implementation, its building blocks are the smoother, the coarsening strategy, and the prolongation operator, the latter two of which determine how information is transferred across the grid hierarchy.
Historically, two families of methods have emerged from different answers to the question of how to build the coarse spaces.

Classical AMG~\cite{RugeStuben1987,Stuben2001} partitions the unknowns at each level, $\Omega_k$, into fine, $\mathcal{F}_k$, and coarse, $\mathcal{C}_k$, using the latter as the next level's unknowns: $\Omega_{k+1}=\mathcal{C}_k$.
Such a coarse-fine (C/F) splitting yields, at each level, a prolongation with the following structure:
\begin{equation}\label{eq:amgreduction}
  P =
  \begin{pmatrix}
    W \\
    \Id_{n_c}
  \end{pmatrix} \in \R^{n \times n_c},
\end{equation}
where $W \in \R^{n_f \times n_c}$ contains the interpolation weights inferring $\mathcal{F}_k$ from $\mathcal{C}_k$.
The classical interpolation formulas compute these weights by assuming that the error varies slowly along strong connections, so that each fine unknown can be approximated by a weighted average of its strongly connected coarse
neighbours.
This assumption holds remarkably well for scalar elliptic operators, where the near-null space is spanned by the constant vector, making classical AMG the method of choice for Poisson-like problems.
However, it suffers when the near-null space is multidimensional, as in systems of \xpdes~arising in structural mechanics, where rigid-body modes must be interpolated exactly for the coarse-grid correction to be effective.

Aggregation-based AMG~\cite{VanMandelBrezina1996} takes the opposite route.
Rather than selecting a subset of the unknowns, it groups them into disjoint aggregates, each contributing one coarse unknown per near-null space vector.
The resulting tentative prolongation, $\hat{P}$, interpolates the near-null space basis $V$ exactly by construction.
That is, $V \subseteq \range(\hat{P})$ holds for any $V$, which makes it naturally suited to systems of \xpdes.
Since aggregates typically span a distance-2 neighbourhood, they also deliver a more aggressive coarsening than a distance-1 C/F splitting.
The tentative prolongation is, however, piecewise constant within each aggregate and therefore too crude to accurately represent smooth error components.
Smoothed Aggregation (SA) remedies this by applying a smoother, such as damped Jacobi with $D = \diag(A)$ and weight $\omega$, to the tentative prolongation:
\begin{equation}\label{eq:SAsmoothing}
  P = \left(\Id - \omega D^{-1} A\right) \hat{P},
\end{equation}
which spreads each aggregate's support over its neighbours and yields prolongation columns resembling piecewise-smooth basis functions.
The price is a denser $P$ and, consequently, a denser Galerkin operator, so truncation strategies are commonly employed to keep the hierarchy sparse~\cite{HuSiefTum2022}.

In this work, we use the AMG provided by the Chronos library~\cite{IsoFriSpiJan21}, which occupies a middle ground between these two paradigms.
Chronos is a classical AMG, in that it relies on a C/F splitting and a prolongation of the form of \cref{eq:amgreduction}.
Its Dynamic Pattern Least Squares (DPLS) prolongation~\cite{PalFraJan19}, however, enforces exact interpolation of multidimensional near-null spaces over a dynamically selected sparsity pattern, thereby, within
the classical framework, recovering the property that makes SA effective for systems of \xpdes.
The subsequent Energy Minimisation (EMIN) step~\cite{JanFraSchOls23} then plays a role analogous to the smoothing in \cref{eq:SAsmoothing}, improving the accuracy of the prolongation.
However, it does so within a prescribed sparsity pattern, so that $P$ remains sparse and no truncation is required.
As a result, Chronos retains classical AMG's efficiency on scalar problems while matching aggregation-based methods on vector ones.
The remainder of this section describes its main components in detail.


\begin{figure}[t!]
\begin{minipage}[t]{0.485\linewidth}
\begin{algorithm}[H]
\caption{Recursive AMG setup}\label{alg:cptAMG}
\small
\begin{algorithmic}[1]
\Procedure{AMG\_SetUp}{$A_k$}
\If {$n_k$ is small enough}
  \State Factorise $A_k = L_k L_k^T$
\Else
  \State Compute $M_k^{-1} \simeq A_k^{-1}$
  \State Set the smoother $\Id_{n_k} - \omega_k M_k^{-1} A_k$
  \State Partition $\Omega_k = \mathcal{F}_k \dotcup \mathcal{C}_k$
  \State Compute $P_k$ from $\mathcal{C}_k$ to $\Omega_k$
  \State Compute $A_{k + 1} = P^T_k A_k P_k$\label{line:Ac}
  \State \textsc{AMG\_SetUp}$(A_{k+1})$
\EndIf
\EndProcedure
\end{algorithmic}
\end{algorithm}
\end{minipage}\hfill
\begin{minipage}[t]{0.485\linewidth}
\begin{algorithm}[H]
\caption{AMG V$(\nu_1,\nu_2)$-cycle}\label{alg:applyAMG}
\small
\begin{algorithmic}[1]
\Procedure{AMG\_Apply}{$A_k$, $y_k$, $z_k$}
\If{$k$ is the last level}
  \State Solve $L_k L^T_k z_k = y_k$
\Else
  \State Smooth $\nu_1$ times from $s_k = 0$
  \State Restrict $r_{k+1} = P^T_k (y_k - A_k s_k)$\label{line:rc}
  \State \textsc{AMG\_Apply}$(A_{k+1}, r_{k+1}, h_{k+1})$
  \State Prolongate $h_k = P_k h_{k+1}$
  \State Update $s_k \leftarrow s_k + h_k$
  \State Smooth $\nu_2$ times from $z_k = s_k$
\EndIf
\EndProcedure
\end{algorithmic}
\end{algorithm}
\end{minipage}
\end{figure}


\subsection{Coarsening}\label{subsec:pmis}

The coarsening algorithm operates on the graph of strong connections rather than on $A$'s full adjacency, discarding couplings that are too weak to carry meaningful error information.
Following the classical criterion \cite{RugeStuben1987}, unknown $i$ depends strongly on unknown $j$ whenever:
\begin{equation}\label{eq:soc}
  -a_{ij} \geq \theta \max_{k \neq i} \left\{ -a_{ik} \right\},
  \qquad \theta \in (0,1],
\end{equation}
and we denote by $S$ the corresponding strength-of-connection (SoC) matrix, whose nonzero pattern collects all such couplings, and by $\mathcal{N}^s_i = \{ j : s_{ij} \neq 0 \}$ the strong neighbourhood of $i$, that is, the unknowns on which $i$ strongly depends.
$S$ is not symmetric in general.
For instance, across a jump in the coefficients of the underlying \xpde, an unknown on the side of the smaller coefficient depends strongly on its neighbour across the jump, whereas the reverse need not hold.
We therefore also denote by $\mathcal{N}_i = \{ j : s_{ij} \neq 0 \text{ or } s_{ji} \neq 0 \}$ the neighbours of $i$ in the undirected $S \cup S^T$ graph.
The C/F splitting is then computed on the graph of $S$, aiming for a set $\mathcal{C}$ of coarse unknowns that is as small as possible, while ensuring that every remaining (fine) unknown depends strongly on at least one coarse unknown.

The original Ruge--St\"uben coarsening is unsuitable for massively parallel computers, as it relies on an inherently sequential greedy algorithm, further refined by a second pass that guarantees that any two strongly connected fine unknowns share at least one common strong coarse neighbour (as required by classical interpolation).
Chronos instead implements the Parallel Modified Independent Set (PMIS)~\cite{Sterck2006} algorithm, a variant of Luby's algorithm~\cite{Luby1986}, summarised in \cref{alg:PMIS}.
Firstly, it assigns each unknown $i$ a weight $w(i)$ equal to the number of its neighbours, $|\mathcal{N}_i|$, plus a random number in $[0,1]$.
Then, each iteration promotes to coarse all unknowns whose weight exceeds that of their unassigned neighbours, and marks as fine the unassigned unknowns that depend on them.
The coarse unknowns promoted in one iteration are thus independent in the graph of $S \cup S^T$, and every fine unknown depends on a coarse one.
Remarkably, including $|\mathcal{N}_i|$ in the weight favours selecting coarse nodes with many connections, leading to smaller independent sets.
The procedure is repeated on the remaining unassigned unknowns until none are left.
Since the decision at each unknown depends only on its immediate neighbourhood, PMIS exposes fine-grained parallelism and maps naturally onto \xgpus, at the cost of dropping the guarantee that strongly connected fine
unknowns share a common coarse neighbour.

The coarsening ratio quantifies its aggressiveness as $n/n_c$, that is, the ratio of the number of unknowns at two consecutive levels.
In addition, the overall cost of the hierarchy is measured by the grid and operator complexities:
\begin{equation}\label{eq:CgrCop}
  \C_{\text{gr}}
    = \frac{\sum_{k} n_k}{n} \qquad
  \C_{\text{op}}
    = \frac{\sum_{k} \nnz\left(A_k\right)}{\nnz\left(A\right)},
\end{equation}
which account for both the hierarchy's memory footprint and the cost of a single V-cycle.
Together, these two metrics summarise the trade-off at the heart of any AMG design: larger coarsening ratios yield shorter hierarchies and lower operator complexities, but they place a heavier burden on the prolongation, which must transfer information across increasingly distant unknowns.

\begin{algorithm}[tbp]
\caption{Parallel Modified Independent Set}
\begin{algorithmic}[1]
\Procedure{PMIS}{$S$}
  \State Initialise the set of unassigned nodes $V = \{1 \dots n\}$
  \For {$i = 1 \dots n$}
     \State Assign the weights $w(i) = \,|\mathcal{N}_i| + \text{rand}([0,1])$
  \EndFor
  \While {$V$ is not empty}
     \For {$i \in V$}
        \If {$w(i) > w(j)$ for every $j$ $\in V \cap \mathcal{N}_i$}
           \State Mark $i$ as coarse
           \State Mark every $j \in V$ with $i \in \mathcal{N}^s_j$ as fine
           \State Remove $i$ and such $j$ from $V$
        \EndIf
     \EndFor
  \EndWhile
\EndProcedure
\label{alg:PMIS}
\end{algorithmic}
\end{algorithm}


\subsection{Smoother}\label{subsec:afsai}

The role of the smoother is to damp the error components that the coarse-grid correction cannot capture, which, for elliptic operators, are the high-frequency ones.
Simple relaxation schemes are not effective for the most challenging real-world applications, for which Chronos employs the \xafsai~\cite{KolYer93,JanFer11}.
It computes a sparse lower triangular factor $G$ such that:
\begin{equation}\label{eq:afsai}
  M^{-1} = G^T G \simeq A^{-1},
\end{equation}
by minimising the Kaporin conditioning number~\cite{Kap94} of the preconditioned matrix over a sparsity pattern that is built adaptively to capture the most relevant couplings of each row.
The setup and application of \xafsai~are embarrassingly parallel, enabling an efficient \xgpu~implementation~\cite{IsoJanBer22}.
However, for the sake of a fair comparison between Chronos and alternative GPU-enabled AMG packages, the simpler damped Jacobi smoother will be used throughout this work, so that differences in convergence stem mainly from coarsening and interpolation.


\subsection{Prolongation}\label{subsec:dplsemin}

Given the C/F splitting, the prolongation must satisfy two competing requirements.
It has to be optimal~\cite{XuZik17}, in the sense that the near-null space of $A$ must lie in its range:
\begin{equation}\label{eq:nearkernel}
  V \subseteq \range(P),
\end{equation}
where $V \in \R^{n \times n_v}$ collects a basis of the $n_v$ lowest-energy modes of $A$, and it has to be sparse, to keep the operator complexity of \cref{eq:CgrCop} under control.
Chronos addresses these requirements in two stages.

In the first stage, DPLS~\cite{PalFraJan19} computes a tentative prolongation satisfying \cref{eq:nearkernel} exactly.
Splitting the near-null space basis according to the C/F partition, $V = [V_f^T, V_c^T]^T$, and recalling the structure of $P$ in \cref{eq:amgreduction}, we can write the requirement of \cref{eq:nearkernel} as the interpolation condition:
\begin{equation}\label{eq:dplscond}
  W V_c = V_f.
\end{equation}
For each fine unknown, DPLS selects a set of interpolatory coarse unknowns among its strong neighbours at a dynamically growing distance, and determines the corresponding row of $W$ by solving a small least-squares problem enforcing \cref{eq:dplscond}, extending the pattern dynamically until the local problem admits an accurate solution.
For scalar problems, where $n_v = 1$, the least-squares problem is trivial, and DPLS reduces to a single-element interpolatory set.

In the second stage, EMIN~\cite{JanFraSchOls23} improves the accuracy of the tentative prolongation by minimising its energy:
\begin{equation}\label{eq:emin}
  P = \argmin_{P \in \mathcal{P}} \tr\left(P^T A P\right)
  \qquad \text{subject to} \qquad
  V \subseteq \range(P),
\end{equation}
where $\mathcal{P}$ denotes the set of matrices whose nonzeros are confined to a prescribed pattern.
The latter is obtained by extending the tentative pattern $\mathcal{T}$ to include all strongly connected neighbours up to distance $r$, which amounts to the symbolic product:
\begin{equation}\label{eq:eminpattern}
  \overline{P}_r = \text{spones}\left(\,(\Id + S)^r\, \overline{T}\right),
\end{equation}
with $\overline{T}$ the binary matrix associated with $\mathcal{T}$.
The constrained minimisation of \cref{eq:emin} is solved using a restricted \xpcg~applied to the columns of $P$, with the tentative prolongation serving as the initial guess.
Since DPLS already satisfies the constraint exactly, the iteration starts from a feasible point, and every subsequent iterate remains feasible, so the minimisation can reduce the energy without compromising the
representation of the near-null space.

Matrix multiplications between $A$ and the current iterates are EMIN's computational core.
Crucially, since the sparsity pattern of the final prolongation is prescribed, redundant entries can be discarded, yielding a considerably cheaper, fixed-pattern variant of \xspgemm, as its symbolic phase is no longer required and the associated communication pattern is set up once and reused across all restricted \xpcg~iterations.

For scalar problems, Chronos also provides the extended+i (Ext+I) interpolation~\cite{DeSFalNolYan08,Li2021}, which interpolates each fine unknown from the coarse unknowns within distance 2.


\subsection{Coarse-grid operator}\label{subsec:rap}

Once the prolongation is available, the coarse-grid operator is obtained via the Galerkin triple product in line~\ref{line:Ac} of \cref{alg:cptAMG}:
\begin{equation}\label{eq:rap}
  A_{k+1} = P_k^T A_k P_k,
\end{equation}
computed as two consecutive \xspgemms, with each row formed independently of the others, thereby enabling efficient \xgpu~implementations~\cite{nsparse,MavIsoJanCelBer25}.
Note that, in line~\ref{line:Ac} of \cref{alg:cptAMG} and line~\ref{line:rc} of \cref{alg:applyAMG}, the restriction operator is taken as $P$'s transpose, which makes the overall AMG operator symmetric and, therefore, compatible with \xpcg.

\medskip
It is worth stressing the asymmetry between the two phases of the AMG in Chronos.
The application in \cref{alg:applyAMG} consists exclusively of \xspmvs~and vector operations, which are memory-bound but perfectly regular and well suited to \xgpus.
The setup in \cref{alg:cptAMG} instead combines graph algorithms, dense local solves, and sparse matrix operations.
Hence, not only does it dominate overall solution costs in the time-dependent problems targeted in this work, but it is also far more challenging to map onto a SIMT architecture.
Reducing setup costs without sacrificing AMG's robustness is the objective of the framework presented in \cref{sec:aggcoar}.

%% file: 3_AggrCoar.tex
Given their relative size, the finest levels dominate the setup and solution costs, as well as their proxies, the grid and operator complexities of \cref{eq:CgrCop}.
Aggressive coarsening leverages this by introducing C/F splittings at distances greater than 1 on the top levels of the hierarchy~\cite{Stuben2001}.
However, many fine points (F-points) then have no coarse point (C-point) within distance 2, beyond the reach of otherwise effective interpolations such as Ext+I, and therefore require longer-distance formulas~\cite{Yang2010}.

Our framework redesigns both the selection and the interpolation.
On the first $n_{\text{AC}}$ levels, the setup of \cref{alg:cptAMG} selects the C-points with the new \xlmis, a GPU-friendly variant of PMIS that coarsens far more aggressively, and computes the prolongation with DPLS+EMIN, whose dynamic pattern reaches distant C-points.
Conversely, the levels below keep PMIS and Ext+I.
We assess both components with a MATLAB twin of Chronos on two model problems.
\texttt{PoisFE} is a finite element discretisation of a Poisson problem on a tetrahedral mesh ($n = 246{,}389$).
\texttt{MultiBubble} is the 7-point finite volume discretisation of the pressure equation of an evolved bubbly flow in a periodic $64 \times 128 \times 64$ grid, with around 80 gas bubbles and a liquid-to-gas density ratio $\rho_l/\rho_g = 10^6$, which causes extreme coefficient contrasts across the bubble interfaces.


\subsection{Coarse node selection}\label{subsec:selection}

An aggressive selection pursues two conflicting goals: few C-points, so that the next levels are small, and a C-point within reach of every F-point, so that it can be interpolated.
We measure distances in the undirected $S \cup S^T$ graph and say that a set of C-points is $r$-\emph{independent} if any two of them are more than $r$ steps apart, and that it has $t$-\emph{coverage} if every F-point reaches a C-point in at most $t$ steps along its dependences.
In short, independence determines how few C-points there are, and coverage how far the interpolation must reach.
With a symmetric $S$, a \xmis~at distance $r$, or \xmis($r$)~\cite{Bell2012}, meets both goals at distance $r$.
PMIS on $S$, instead, targets distance 1 and coarsens far too little for an aggressive level.

Three existing strategies reach further, at different costs.
PMIS on the graph of strong paths of length at most 2, $(\Id+S)^2$, returns an \xmis($2$) when $S$ is symmetric~\cite{Stuben2001,Bell2012}, but an \xspgemm~forms this graph, which is much denser than $S$ and yields a depth-2 halo.
The two-stage selection of hypre~\cite{Yang2010} applies a first PMIS to $S$, and a second one to the graph joining two of the resulting C-points when one depends on the other directly or through an F-point.
This graph is smaller than $S$, but it still requires an \xspgemm, and the rounds of the two selections add up.
Since an F-point whose first-stage C-point is discarded may lie 3 steps from a final one, the two-stage selection is 2-independent (when $S$ is symmetric) with 3-coverage, and coarsens faster than an \xmis($2$).
Finally, the \xgpu~algorithms for an \xmis($2$)~\cite{Bell2012,mis2} avoid the \xspgemm~by propagating the largest weight over distance 2 in every round.
However, they target aggregate roots on a single device, and in a distributed matrix, each propagation step would require its own exchange.

Our \xlmis~reaches the guarantees of the two-stage selection within each process, but with a single selection.
Like the \xgpu~algorithms, it avoids \xspgemms, and like PMIS on $S$, it needs a single depth-1 halo exchange per round.
It rests on two ingredients: labels, which provide the coverage, and a local test, which prevents the C-points of each round from clustering.

\begin{figure}[tbp]
\centering
\includegraphics[width=\linewidth]{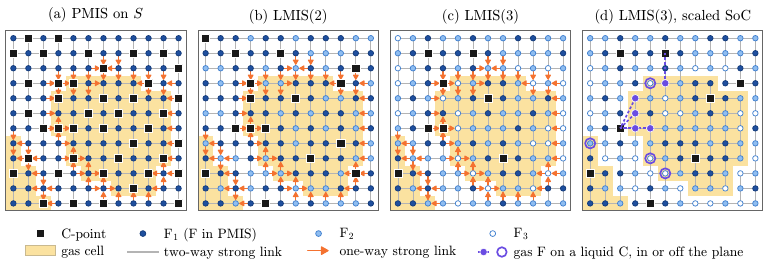}
\caption{Aggressive level of \texttt{MultiBubble} at density ratio $10^6$ on a plane through one bubble; (d) replaces the directed SoC with the scaled SoC of SA (threshold $0.01$).
Overall, (d) attaches $3.0\%$ of the gas F-points to liquid C-points ($0.02\%$ in (c)), and \protect\xpcg~needs $43$ iterations ($19$ in (c)).}
\label{fig:bubble}
\end{figure}

Labels record how far each point is from a C-point along its dependences:
\begin{equation}
  d(i) =
		\begin{cases}
			0, 			& \text{ if } i \text{ is a C-point}, \\
			s, 			& \text{ if } i \text{ is an } \mathrm{F}_s\text{-point}, \\
			\infty, & \text{ if } i \text{ is unassigned},
		\end{cases}
\end{equation}
where an $\mathrm{F}_s$-point reaches a C-point in \emph{at most} $s$ steps (a C-point promoted later may lie closer).
When a point is promoted, the points that depend on it become $\mathrm{F}_1$ in the same round, and in each later round an unassigned point that depends on a point labelled $s < t$ becomes $\mathrm{F}_{s+1}$, so that labels travel one step per round, up to $t$.
Since labels follow dependences only, a point is never labelled through a neighbour that does not influence it, such as a gas point through its liquid neighbours (see \cref{fig:bubble}a--c).

If the points were promoted one at a time, each followed by its labels, the labels alone would return an \xmis($t$) when $S$ is symmetric.
On a \xgpu, however, all the unassigned points of a round decide at once, on the labels left by the previous round, so two nearby points can be promoted together before either has labelled its surroundings.
Labels alone then leave many C-points with another C-point within distance 2, and coarsen less.

\xlmis($t$) restores 2-independence with a test whereby a point is promoted only if it is heavier than every unassigned point within distance 2, not only than its unassigned neighbours.
A first sweep computes, for every point $j$, the largest weight $\hat{w}(j)$ among the unassigned points of $\{j\} \cup \mathcal{N}_j$, and a second sweep promotes $i$ only if $\hat{w}(j) = w(i)$ for every $j \in \{i\} \cup \mathcal{N}_i$.
This is the two-step propagation of~\cite{Bell2012,mis2}, kept within each process, so it needs no additional communication.

Distance 2 is also how far labels reach before the next decisions, as a new C-point marks its dependants $\mathrm{F}_1$ in its own round, and their dependants read these marks at the start of the next round.
Within a process, the test thus forbids promotions within distance 2 in the same round, and the labels in later rounds, so that, when $S$ is symmetric, \xlmis(2) returns an \xmis($2$) without forming $(\Id+S)^2$.
A point 3 steps away, however, finds no label in the next round, while the new C-point, no longer unassigned, escapes any test, even one at distance 3.
The test therefore remains at distance 2 for all $t$, with $t$ only determining the coverage.

\Cref{alg:lmis} summarises \xlmis($t$).
Every decision reads the labels and weights at the start of the round, so the result does not depend on the order in which the points of a round are processed.
On a distributed matrix, line~\ref{line:lmis:wmax} covers the points each process owns, line~\ref{line:lmis:C} compares $w(i)$ directly with the weights of the unassigned ghost neighbours, and a remote point that depends on a new C-point becomes an $\mathrm{F}_1$-point in the next round, after the exchange of line~\ref{line:lmis:exchange}.
\Cref{prop:lmis} states the resulting guarantees.

\begin{algorithm}[tbp]
\caption{Labelled Modified Independent Set}
\label{alg:lmis}
\begin{algorithmic}[1]
\Procedure{LMIS}{$S$, $t$}
  \State Set $V = \{1 \dots n\}$ and $w(i) = |\mathcal{N}_i| + \text{rand}([0,1])$ for all $i$
  \State Initialise labels $d(i) = \infty$ for all $i$ \hfill (unassigned)
  \While {$V$ is not empty}
     \State Compute $\hat{w}(j) = \max \{ w(l) : l \in V \cap (\{j\} \cup \mathcal{N}_j) \}$ for every point $j$\label{line:lmis:wmax}
     \State Set start-of-round labels: $\bar{d} \leftarrow d$\label{line:lmis:copy}
     \ForAll {$i \in V$}\label{line:lmis:decide-loop}
        \State Compute $d_{\min} = \min \{ \bar{d}(j) : j \in \mathcal{N}^s_i \}$
        \If {$d_{\min} < t$}\label{line:lmis:F}
           \State Set $d(i) \leftarrow \min \{ d(i), d_{\min} + 1 \}$ \hfill ($\mathrm{F}_{d(i)}$-point)
        \ElsIf {$\hat{w}(j) = w(i)$ for every $j \in \{i\} \cup \mathcal{N}_i$}\label{line:lmis:C}
           \State Mark $i$ as coarse, $d(i) = 0$ \hfill ($\mathrm{C}$-point)
           \State Set $d(j) \leftarrow \min \{ d(j), 1 \}$ for all $j$ with $i \in \mathcal{N}^s_j$ \hfill ($\mathrm{F}_1$ unless $\mathrm{C}$)\label{line:lmis:relabel}
        \EndIf
     \EndFor
     \State Remove from $V$ every point with $d < \infty$
     \State Exchange the labels on process interfaces\label{line:lmis:exchange}
  \EndWhile
\EndProcedure
\end{algorithmic}
\end{algorithm}

\begin{proposition}\label{prop:lmis}
Let the weights be distinct and ${t \geq 2}$.
In each round of \cref{alg:lmis}, let the unassigned points decide concurrently on the labels at the start of the round, and let the ghost labels be refreshed from their owners at the end of the round.
Then \cref{alg:lmis} terminates, and the following statements hold:
\begin{enumerate}[(i)]
	\item Every F-point $i$ reaches a C-point in at most $d(i) \leq t$ steps along dependences.
	\item If a C-point $c$ depends on a C-point $c'$, then $c'$ was promoted in a later round than $c$.
	\item If a C-point $c$ depends on a point $m$ that depends on a C-point $c'$, all three on the same process, then $c'$ was promoted in a later round than $c$.
\end{enumerate}
\end{proposition}

\begin{proof}
Every write keeps the smallest of the old and new labels, and owners never take a label from a ghost copy, so labels only decrease and C-points keep $d = 0$.
(i) A label $s \geq 1$ is written either by a promoted point that $i$ depends on, with $s = 1$, or by line~\ref{line:lmis:F} after reading a point that $i$ depends on with label $s - 1$, so induction on $s$ yields a path of at most $s$ dependences to a point with $d = 0$, which remains a C-point.
(ii) If $c$ and $c'$ were promoted in the same round, each compared its weight with the other's, through $\hat{w}$ or directly for a ghost point, so each would have to be heavier than the other.
If $c'$ was promoted first, then $d(c) \leq 1$ from then on, directly on the process of $c'$ or through line~\ref{line:lmis:F} one round later otherwise, so $c$ was never promoted.
(iii) In a common round, $c$ and $c'$ would both pass the test only if $w(c) = \hat{w}(m) = w(c')$.
If $c'$ was promoted first, then $m$ is not a C-point, by (ii), and $d(m) \leq 1 < t$ from then on, so line~\ref{line:lmis:F} labels $c$ in a later round.
Finally, the heaviest unassigned point of each round is labelled or promoted, so $V$ shrinks at every round.
\end{proof}

\begin{corollary}\label{cor:lmis}
Under the assumptions of \cref{prop:lmis}, \xlmis($t$) is a selection with $t$-coverage.
Moreover, in the graph of $S \cap S^T$, whose links are strong in both directions, it is 2-independent within each process and 1-independent across process interfaces.
In particular, on a single process, if $S$ is symmetric, \xlmis($t$) is 2-independent with $t$-coverage, and \xlmis(2) returns an \xmis($2$).
\end{corollary}

\begin{proof}
The $t$-coverage is \cref{prop:lmis}(i).
If two C-points $c$ and $c'$ were joined by a link of $S \cap S^T$, each would depend on the other, and (ii), applied both ways, would make each promoted later than the other.
If they were joined by a path $c$--$m$--$c'$ of $S \cap S^T$ within one process, then $c$ would depend on $c'$ through $m$ and $c'$ on $c$ through $m$, and (iii) would give the same contradiction.
If $S$ is symmetric, $S \cap S^T = S \cup S^T$.
\end{proof}

\Cref{cor:lmis} says nothing about links that are strong in one direction only, and (ii) and (iii) do allow C-points joined through them, since a C-point may depend on a C-point promoted later, which did not label it.
The $t$-coverage of (i), in turn, relies on writes that keep the smallest label, so that a new C-point never demotes an earlier one, which the \xgpu~kernel ensures by never overwriting a C-point.

\begin{table}[tbp]
\centering
\footnotesize
\caption{Coarse node selections on the aggressive level ($\theta = 0.15$), medians over three seeds.
Except for PMIS on $S$, every pair of C-points within distance 2 is joined through a one-way link.}
\label{tab:selection}
\setlength{\tabcolsep}{4.2pt}
\begin{tabular}{lrrrr}
\toprule
 & PMIS on $S$ & Two-stage & \xlmis(2) & \xlmis(3) \\
\midrule
\multicolumn{5}{l}{\texttt{PoisFE}} \\
\quad Rounds & 9 & 16 & 21 & 13 \\
\quad $n/n_c$ & 4.2 & 22.6 & 15.1 & 30.4 \\
\quad C-points with another within distance 2 (\%) & 100.0 & 16.3 & 24.2 & 8.1 \\
\quad F-points 3 steps from a C-point (\%) & 0.0 & 6.8 & 0.0 & 13.4 \\
\midrule
\multicolumn{5}{l}{\texttt{MultiBubble}} \\
\quad Rounds & 7 & 16 & 13 & 10 \\
\quad $n/n_c$ & 3.2 & 15.9 & 10.7 & 18.9 \\
\quad C-points with another within distance 2 (\%) & 99.9 & 11.6 & 12.9 & 10.1 \\
\quad F-points 3 steps from a C-point (\%) & 0.0 & 8.2 & 0.0 & 15.0 \\
\bottomrule
\end{tabular}
\end{table}

\Cref{tab:selection} compares \xlmis($t$) with PMIS and the two-stage selection, with the MATLAB twin deciding the points of a round concurrently, as on a \xgpu.
\xlmis(3) coarsens the most and leaves the fewest C-points within distance 2 of each other, all of them joined through one-way links, as \cref{prop:lmis} allows.
\xlmis(2), with the same weights, returns exactly the C-points of PMIS on $(\Id+S)^2$, without the \xspgemm.

\xlmis(3) also needs somewhat fewer rounds than the two-stage selection.
The test postpones most of the points that labels alone would promote in the first round, which are then settled over a tail of rounds, and a higher coverage shortens this tail by labelling more points after each wave of promotions.
Coverages beyond 3 coarsen further but, as \cref{subsec:longrange,subsec:aggvsstd} show, do not pay off.
Likewise, a test at distance 3 requires a third sweep and more rounds for about the same coarsening.

Across processes, the test reduces to the ghost-neighbour comparison of PMIS, so two C-points may end up distance-2 apart on either side of an interface.
Exchanging $\hat{w}$ would prevent this at the price of a second exchange per round, whereas such pairs remain very rare, as \cref{subsec:scaling} shows.
Hence, like the Hybrid Modified Independent Set (HMIS)~\cite{Sterck2006}, \xlmis~applies a stricter rule within each process than across its interfaces, but both rules are parallel.
Each point decides on its own row and the data of its neighbours, with a single depth-1 halo exchange per round and no \xspgemm, which makes \xlmis($t$) a communication-reducing variant of PMIS and Luby's algorithm~\cite{Luby1986}.
\Cref{sec:numres} confirms that on \xgpus, \xlmis~takes only a small fraction of the setup, and that its number of rounds does not grow with the number of processes.
Its price lies elsewhere, as a sizeable fraction of the F-points is 3 steps from the nearest C-point.


\subsection{Long-range interpolation}\label{subsec:longrange}

The F-points 3 steps from a C-point lie beyond the reach of the distance-2 and otherwise effective Ext+I, which combines two distance-1 blocks of $A$~\cite{DeSFalNolYan08,Li2021}.
Multipass interpolation~\cite{Stuben2001,Yang2010} reaches any distance with a low setup cost by interpolating the F-points in successive passes from previously interpolated points, but it is less accurate.
Two-stage interpolation~\cite{Yang2010} multiplies the operator that interpolates the F-points from the first-stage C-points by the one that interpolates these from the final C-points.
Its Ext+I variant, 2s-ei, is more accurate but denser, so it is commonly truncated~\cite{Yang2010}, also in its \xgpu-tailored \xspgemm-based form~\cite{Li2021}.
It also needs the intermediate C-points of the two-stage selection, which \xlmis(3) does not produce.
On a 2-coverage splitting, such as that of \xlmis(2), regular Ext+I still applies.

An interpolation for \xlmis($t$) must therefore reach up to $t$ steps, but only as far as each F-point requires, to keep $P$ sparse.
Our AMG reduction-based preconditioners faced the same requirement, as the coarse unknowns of the first level, dictated by the problem structure~\cite{AAB24sisc,AAB24cmame}, leave many F-points surrounded only by F-points.
There, Ext+I proved ineffective, whereas DPLS+EMIN kept convergence close to that of the standard \xamg~while making the hierarchy significantly lighter.
We carry DPLS+EMIN over to the aggressive levels of a general classical \xamg, where DPLS provides the reach that $t$-coverage demands, and EMIN the accuracy.

Since DPLS widens its search along dependences until it finds a C-point, its reach adapts to the splitting, and \cref{cor:lmis} ensures that it never needs more than $t$ steps.
For scalar problems, however, its single entry per row yields a piecewise-constant tentative prolongation that converges poorly.
EMIN restores convergence by minimising the energy on the extended pattern $\overline{P}_1$ of \cref{eq:eminpattern}, whose row $i$ collects the C-points that DPLS assigned to $i$ and to the points $i$ depends on, capped at the strongest few with precedence to the DPLS entry, so that every iterate keeps reproducing the constant.
Unlike multipass and two-stage interpolations, which compose local formulas, EMIN then optimises all the weights jointly with a few restricted \xpcg~iterations.
Since the pattern depends only on the splitting, however far DPLS had to search, $P$ and hence $A_{k+1}$ stay sparse without truncation.

On a distributed matrix, the search of DPLS crosses process interfaces through ghost rows of $S$, which Chronos makes $t$ layers deep, so that F-points next to an interface also find the C-point that $t$-coverage guarantees.
With a shallower halo, some of them find none and leave rows of $P$ empty, which stalls \xpcg~on a second aggressive level.

We take $n_{\text{AC}} = 1$, since more aggressive levels reduce complexity but make the iterations problem-dependent, as \cref{subsec:aggvsstd} will show.
Every level is pre- and post-smoothed by one sweep of damped Jacobi, and the \xamg~preconditions \xpcg.
Being the same everywhere, the smoother leaves the coarse spaces as the only difference between hierarchies, and, being light, it leaves more of the error to the coarse-grid correction, which exposes the weaknesses of the interpolation.

Besides the number of iterations, $n_{\text{it}}$, we report the average number of entries per row of $W$, $\nnz(W)/n_f$, which measures how dense, and hence how costly, each interpolation is, and the energy of the aggressive level, $E = \tr(P^T A P)$, relative to that of DPLS on the same splitting.
A lower energy usually, though not always, means faster convergence~\cite{XuZik17,JanFraSchOls23}.
Finally, the work per digit of accuracy (WPD)~\cite{Manteuffel2019},
\begin{equation}\label{eq:wpd}
  \text{WPD} = \frac{\C_{\text{op}}\, n_{\text{it}}}{\log_{10}\left( \|r_0\| / \|r_{n_{\text{it}}}\| \right)},
\end{equation}
with $r_j$ the residual at iteration $j$, weighs the iterations by the cost of each V-cycle.
However, the WPD counts the solution phase only, whereas the setup, which aggressive coarsening mainly targets, is timed in \cref{sec:numres}.

\begin{table}[tbp]
\centering
\footnotesize
\caption{Interpolations on the aggressive level ($\theta = 0.15$), with PMIS and Ext+I below ($\theta = 0.25$); PMIS rows: Ext+I or Ext+I(4) on every level.
(4): four largest entries per row; DPLS+Jacobi: one sweep of \cref{eq:SAsmoothing}, $\omega = 4/(3\lambda_{\max}(D^{-1}A))$; EMIN: at most four entries per row, five iterations.
\protect\xpcg~from $x_0 = 0$ to $10^{-8}$, zero-mean random right-hand side, medians over three seeds.}
\label{tab:longrange}
\setlength{\tabcolsep}{4pt}
\begin{tabular}{llccrrccrr}
\toprule
 & & \multicolumn{4}{c}{\texttt{PoisFE}} & \multicolumn{4}{c}{\texttt{MultiBubble}} \\
\cmidrule(lr){3-6} \cmidrule(lr){7-10}
Splitting & Interpolation & $\frac{\nnz(W)}{n_f}$ & $\frac{E}{E_{\text{DPLS}}}$ & $n_{\text{it}}$ & WPD & $\frac{\nnz(W)}{n_f}$ & $\frac{E}{E_{\text{DPLS}}}$ & $n_{\text{it}}$ & WPD \\
\midrule
PMIS & Ext+I & 6.88 & 0.31 & 23 & 10.55 & 6.78 & 0.35 & 13 & 8.81 \\
 & Ext+I(4) & 3.89 & 0.33 & 24 & 6.38 & 3.98 & 0.38 & 16 & 5.67 \\
\midrule
Two-stage & Multipass & 1.58 & 0.58 & 47 & 6.74 & 1.53 & 0.69 & 24 & 4.60 \\
 & 2s-ei & 5.35 & 0.19 & 44 & 7.45 & 4.80 & 0.25 & 19 & 4.77 \\
 & 2s-ei(4) & 3.49 & 0.20 & 44 & 6.81 & 3.39 & 0.26 & 20 & 4.30 \\
 & DPLS+EMIN & 2.93 & 0.18 & 42 & 6.26 & 3.20 & 0.22 & 18 & 3.66 \\
\midrule
\xlmis(2) & Ext+I & 2.40 & 0.37 & 40 & 6.53 & 2.36 & 0.46 & 19 & 4.64 \\
 & DPLS & 1.00 & 1.00 & 45 & 6.59 & 1.00 & 1.00 & 26 & 5.15 \\
 & DPLS+Jacobi & 4.39 & 0.34 & 40 & 6.81 & 3.78 & 0.24 & 16 & 3.74 \\
 & DPLS+EMIN & 3.23 & 0.17 & 37 & 6.10 & 3.53 & 0.21 & 16 & 4.06 \\
\midrule
\xlmis(3) & Multipass & 1.51 & 0.59 & 48 & 6.64 & 1.50 & 0.68 & 25 & 4.46 \\
 & DPLS & 1.00 & 1.00 & 51 & 6.91 & 1.00 & 1.00 & 31 & 5.12 \\
 & DPLS+Jacobi & 3.46 & 0.36 & 47 & 6.73 & 3.23 & 0.27 & 20 & 3.57 \\
 & DPLS+EMIN & 2.69 & 0.18 & 44 & 6.23 & 3.09 & 0.22 & 19 & 3.62 \\
\bottomrule
\end{tabular}
\end{table}

\Cref{tab:longrange} first shows why DPLS alone is insufficient, as its single entry per row reaches every F-point but requires the most iterations.
EMIN adds a few entries per row, restoring convergence.
On every aggressive splitting, DPLS+EMIN has the lowest energy and the fewest iterations, which DPLS+Jacobi matches once, with fewer entries per row than DPLS+Jacobi or 2s-ei, even truncated.
As in~\cite{JanFraSchOls23}, energy minimisation thus yields sparser prolongations than a Jacobi sweep and converges at least as fast, while the energy largely ranks the interpolations as the iterations do.
Multipass interpolation is sparse but slow, whereas 2s-ei is dense, and truncating it may increase the number of iterations.
Regarding \xlmis(2), Ext+I reaches every F-point with fewer entries per row but requires much higher energy and more iterations, so under aggressive coarsening it lacks not only reach but also accuracy.

Raising the coverage from 2 to 3 pays off as well, since the faster coarsening of \xlmis(3) only costs a few extra iterations.
Conversely, higher coverages lose more in iteration count than they gain in reducing complexity.
Overall, according to the WPD, \xlmis(3) with DPLS+EMIN is the best (or near-best) configuration.
With PMIS and Ext+I on every level, the standard hierarchy converges in fewer iterations.
However, its far denser coarse levels make each of them so expensive that its WPD is never lower, even with truncated Ext+I.
\Cref{sec:numres} confirms these trends in large-scale parallel runs.


\subsection{Connection to smoothed aggregation}\label{subsec:sa}

\Cref{sec:amg} placed Chronos between classical and aggregation-based \xamg, and its aggressive level brings it even closer to SA.
Each C-point is the root of an aggregate formed by the F-points that DPLS attaches to it, and DPLS returns the tentative prolongation of unsmoothed aggregation on these aggregates~\cite{VanMandelBrezina1996}.
The DPLS+Jacobi rows in \cref{tab:longrange} are thus SA's prolongation, while EMIN serves as its smoothing within a prescribed pattern.
Parallel implementations of SA root their aggregates at an \xmis($2$)~\cite{Bell2012,mis2}, which \xlmis(2) returns on a symmetric graph, whereas \xlmis(3) coarsens faster still.
Root-node \xamg~\cite{root-node-amg} is the closest relative of this combination, as it also keeps one root per aggregate as a C-point and minimises the energy on a prescribed pattern.

What differs is the graph on which the aggregates are built.
Aggregation partitions an undirected graph, so SA, like root-node \xamg, measures strength symmetrically, typically as $|a_{ij}| > \theta \sqrt{a_{ii} a_{jj}}$~\cite{VanMandelBrezina1996,root-node-amg}.
\xlmis~needs a symmetric graph only for independence, while its labels, DPLS, and the EMIN pattern follow dependences, so the aggressive level preserves the directed classical strength of \cref{eq:soc}, which is one-way across coefficient jumps.
Each bubble of \texttt{MultiBubble} adds an algebraically smooth mode, nearly constant on the bubble~\cite{vuik-layered-contrast,tang-vuik-bubbly}, which the coarse space captures only if gas F-points interpolate from gas C-points.
However, as \cref{fig:bubble}d shows, the scaled measure also links gas cells to their liquid neighbours, so DPLS attaches some gas F-points to liquid C-points.
Every bubble still has its own C-points, but these misplaced attachments slow convergence dramatically as the density ratio increases.
Conversely, directed strength keeps it practically insensitive to the ratio, a trend that \cref{subsec:aggvsstd} will illustrate at scale.
SA can handle such problems with strength measures designed for coefficient variation~\cite{HuSiefTum2022}, even incorporating material data beyond the coefficient matrix~\cite{material-aware-sa}.
Our aggressive level, instead, keeps the directed classical strength, read from the matrix entries alone, while coarsening faster than an \xmis($2$)-rooted aggregation.

%% file: 4_NumRes.tex
This section assesses the aggressive coarsening framework of \cref{sec:aggcoar} at scale, on up to 64 \xgpus.
Throughout, we judge each configuration by the sum of its setup and solution times, since the setup must be repeated whenever the matrix changes, as happens with the multiphase flows motivating this work.


\subsection{Experimental setup and test problems}\label{subsec:setting}

All experiments were run on the AMELIA cluster at CNR-IAC in Naples, whose nodes are equipped with two Intel Xeon Gold 6338 \xcpus~and four NVIDIA A30 \xgpus~with 24~GB of memory each, and are interconnected through a 200~Gb/s HDR InfiniBand network.
We compare Chronos~\cite{IsoFriSpiJan21} with hypre~3.2~\cite{hypre-gpu} and AmgX~2.5.0~\cite{amgx}, the reference classical \xamg~libraries on \xgpus, all built with CUDA~12.3 and run with one \xmpi~process per \xgpu~card.
As recommended, hypre is linked to Umpire~v2026.07.1~\cite{umpire} for \xgpu~memory pooling.
Chronos builds its entire hierarchy on the \xgpus, including \xlmis~selection and DPLS+EMIN prolongation, and its \xspgemms~rely on the multi-\xgpu~kernel of~\cite{MavIsoJanCelBer25}.

In every library, the \xamg~preconditions \xpcg~as a V(1,1)-cycle with damped Jacobi as pre- and post-smoother, the single option that the three libraries share, so that differences in convergence come mainly from coarsening and interpolation.
Chronos uses directed strength on every level.
Its standard configuration, std, applies PMIS and Ext+I at every level, while $n$\xlmis$t$ uses \xlmis($t$) and DPLS+EMIN on the first $n$ levels.
Unless otherwise stated, we use 1\xlmis3.
The BoomerAMG preconditioner of hypre uses PMIS and Ext+I on its standard levels, and the two-stage selection~\cite{Yang2010} on its aggressive levels, with either multipass interpolation (AC-mp) or the \xspgemm-based form of 2s-ei~\cite{Li2021} (AC-2s).
AmgX uses PMIS with distance-2 interpolation, and multipass interpolation on its aggressive levels (AC).
For both libraries, std has no aggressive level, and the other configurations coarsen aggressively only on the first level, since a second aggressive level slowed hypre down on every problem and did not consistently accelerate AmgX.

\begin{figure}[tbp]
\centering
\begin{subfigure}[b]{0.56\linewidth}
  \centering
  {\hfill\scriptsize$\longleftarrow\mathbf{g}$\par}\vspace{1pt}
  \includegraphics[width=\linewidth]{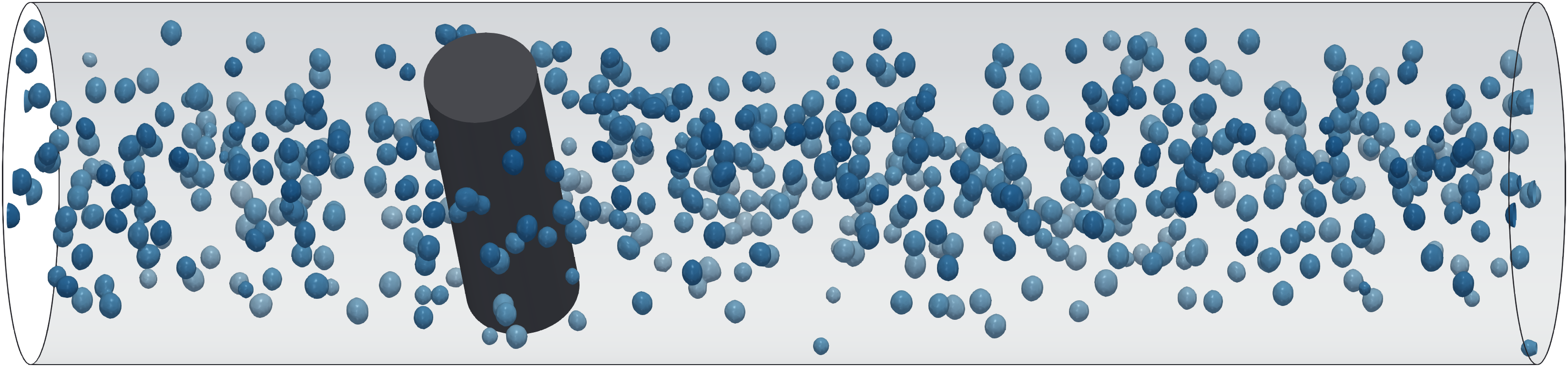}\par\vspace{3pt}
  \includegraphics[width=0.9757\linewidth]{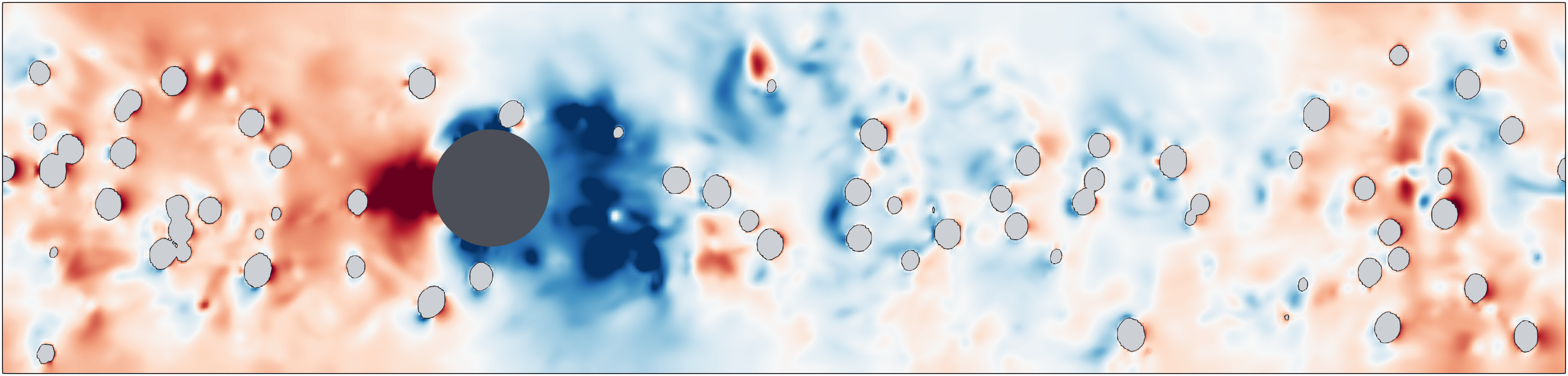}
  \caption{\texttt{BubblyPipe}}
\end{subfigure}\hfill
\begin{subfigure}[b]{0.40\linewidth}
  \centering
  \includegraphics[width=\linewidth]{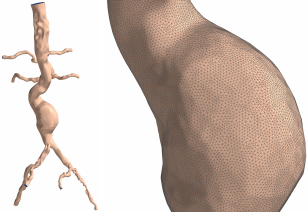}
  \caption{\texttt{Aorta}}
\end{subfigure}
\caption{(a) Bubbles rising through a pipe past an obstacle, and pressure field on the mid-plane.
(b) Aneurysm geometry and surface mesh of its sac before refinement.}
\label{fig:testcases}
\end{figure}

\Cref{tab:problems} summarises the test problems.
\texttt{Aorta} and \texttt{BubblyPipe}, shown in \cref{fig:testcases}, are used to compare configurations and libraries, whereas the simpler \texttt{Pois7} is only used for weak scaling.
\texttt{Aorta} is the P1 finite element discretisation of the Laplace operator on the abdominal aortic aneurysm of case 0031\_H\_ABAO\_AAA of~\cite{jolleylab-suite}, a geometry from the Vascular Model Repository~\cite{vmr}, meshed with Netgen~\cite{netgen} and refined twice uniformly.
One unknown is eliminated to remove the constant null space of the Neumann problem, and the right-hand side is random with zero mean.

\texttt{BubblyPipe} represents the multiphase flows that motivate this work.
Incompressible \xcfd~solvers based on a projection method~\cite{Chorin1968} require, at every time step, to solve the following pressure Poisson equation:
\begin{equation}\label{eq:presspoisson}
  \nabla \cdot \left( \frac{1}{\rho} \nabla p \right) = \frac{1}{\Delta t} \nabla \cdot \mathbf{u}^{*},
\end{equation}
where $\mathbf{u}^{*}$ is the predicted velocity, $\Delta t$ the time step and $\rho$ the density.
We take the phase field of a bubbly flow rising through a pipe past a transverse cylinder, simulated with Briscola~\cite{briscola}, which discretises \cref{eq:presspoisson} with finite volumes on Cartesian grids and represents the cylinder by immersed boundaries.
From it, we assemble the pressure matrices on three grids, G1 to G3, for liquid-to-gas density ratios $\rho_l/\rho_g$ of $10$, $10^3$ and $10^6$, with the physical right-hand side and one unknown fixed to remove the constant null space.
Across the interfaces of hundreds of bubbles, the coefficient then jumps by the density ratio, a contrast that makes bubbly flows hard for preconditioners~\cite{vuik-layered-contrast,tang-vuik-bubbly}.

\begin{table}[tbp]
\centering
\footnotesize
\caption{Test problems and number of \protect\xgpus~used, unless stated otherwise.
\protect\xpcg~to $10^{-8}$; median times over at least three runs.}
\label{tab:problems}
\begin{tabular}{llrrrr}
\toprule
Problem & Discretisation & $n$ ($10^6$) & $\nnz(A)$ ($10^6$) & \xgpus & $n$/\xgpu~($10^6$) \\
\midrule
\texttt{Aorta}      & P1 finite elements               & 53.7         & 799.0          & 8       & 6.7 \\
\texttt{BubblyPipe} & G1, $128 \times 128 \times 512$  & 8.4          & 58.5           & 2       & 4.2 \\
                    & G2, $192 \times 192 \times 768$  & 28.3         & 197.6          & 4       & 7.1 \\
                    & G3, $256 \times 256 \times 1024$ & 67.1         & 468.7          & 8       & 8.4 \\
\texttt{Pois7}      & 7-point, $200^3$ to $800^3$      & 8.0 to 512.0 & 55.8 to 3580.2 & 1 to 64 & 8.0 \\
\bottomrule
\end{tabular}
\end{table}

\subsection{Aggressive coarsening at scale}\label{subsec:aggvsstd}

\begin{figure}[tbp]
\centering
\includegraphics[width=\linewidth]{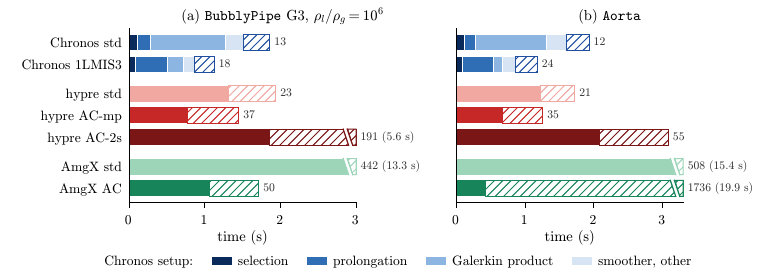}
\caption{Setup (solid) and solution (hatched) times on 8 \protect\xgpus, with the \protect\xpcg~iterations at the end of each bar.
The setup of Chronos is split into its phases, summed over the levels, and cut bars give their total time.}
\label{fig:times}
\end{figure}

We first assess the effects of aggressive coarsening on Chronos, starting with the setup, whose phases are shown in \cref{fig:times}.
In std, the Galerkin product dominates the setup, as PMIS and Ext+I make the coarse operators denser from one level to the next.
The aggressive level of 1\xlmis3 reduces the operator complexity by up to $3.4\times$, which considerably shrinks the Galerkin product and also makes the selection and smoother setup cheaper on the levels below.
In exchange, the prolongation becomes the most expensive phase, as DPLS+EMIN replaces Ext+I at the aggressive level.
The selection, \xlmis~included, takes only a small fraction of the setup.

\begin{figure}[tbp]
\centering
\includegraphics[width=\linewidth]{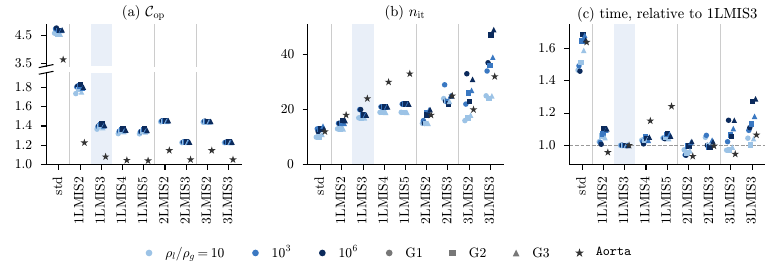}
\caption{Configurations of Chronos on \texttt{BubblyPipe} and \texttt{Aorta}, with the \protect\xgpus~of \cref{tab:problems} and the thresholds of \cref{tab:longrange}: (a) operator complexity, (b) \protect\xpcg~iterations and (c) total time relative to 1\protect\xlmis3.}
\label{fig:sweep}
\end{figure}

Altogether, the setup is up to 47\% shorter, although it still dominates the overall solution time.
The lighter hierarchy needs some extra iterations, but each V-cycle is much cheaper, so solution time does not increase.
As a result, 1\xlmis3 is up to $1.7\times$ faster than std, as shown in \cref{fig:sweep}c.
Its peak \xgpu~memory is also up to $1.7\times$ lower, for instance from 74.3 to 44.8~GB in total on the 8 \xgpus~of G3, and from 9.8 to 5.9~GB on the most loaded one.

\Cref{fig:sweep} places 1\xlmis3 among the other Chronos configurations and, at scale, confirms the choices made in \cref{sec:aggcoar}.
With a single aggressive level, the iterations depend little on the grid or the density ratio, whatever the coverage.
Coverage 3 is again the best trade-off, faster than coverage 2 on every problem but \texttt{Aorta}, while higher coverages add iterations that their lighter hierarchies do not repay.
Further aggressive levels lower the complexity even more, but their iterations start to depend on the problem, and grow with the density ratio once a third level is added.
The strongest alternative, 2\xlmis2, is faster on some problems and slower on others, always within 7\% of 1\xlmis3.
However, its iterations grow as \texttt{BubblyPipe} is refined at high density ratios, whereas 1\xlmis3 keeps them flat with a lighter hierarchy and a single selection.
A single \xlmis(3) level is thus the most robust choice.

The last ingredient is the directed strength that Chronos uses on every level.
\Cref{tab:strength} confirms at scale what \cref{fig:bubble}d showed on \texttt{MultiBubble}, here with the classical strength symmetrised by union.
At a density ratio of 10, the two strengths behave alike, as most links across the bubble interfaces are strong in both directions.
As the ratio grows, symmetric strength makes 1\xlmis3 need up to $35\times$ more iterations, and even std, whose Ext+I weights scale with the coefficients, degrades markedly.
Directed strength, instead, keeps 1\xlmis3 within 20 iterations for every density ratio and grid, and on \texttt{Aorta}, which has no coefficient jumps, it barely changes 1\xlmis3 and only slightly raises the complexity of std.

\begin{table}[tbp]
\centering
\footnotesize
\caption{\texttt{BubblyPipe}: Chronos iterations with $S$ (directed) and $S\cup S^T$ (symmetric).}
\label{tab:strength}
\setlength{\tabcolsep}{4.2pt}
\begin{tabular}{ccrrrrrrrrr}
\toprule
 & & \multicolumn{3}{c}{G1} & \multicolumn{3}{c}{G2} & \multicolumn{3}{c}{G3} \\
\cmidrule(lr){3-5} \cmidrule(lr){6-8} \cmidrule(lr){9-11}
Configuration & Strength & $10$ & $10^3$ & $10^6$ & $10$ & $10^3$ & $10^6$ & $10$ & $10^3$ & $10^6$ \\
\midrule
std           & directed  & 10 & 13 & 12  & 10 & 13 & 13  & 11 & 14 & 13  \\
              & symmetric & 9  & 24 & 146 & 9  & 14 & 76  & 9  & 19 & 107 \\
1\xlmis3      & directed  & 17 & 20 & 20  & 17 & 18 & 18  & 17 & 18 & 18  \\
              & symmetric & 17 & 39 & 708 & 17 & 39 & 481 & 17 & 38 & 464 \\
\bottomrule
\end{tabular}
\end{table}


\subsection{Comparison with hypre and AmgX}\label{subsec:packages}

\begin{figure}[tbp]
\centering
\includegraphics[width=\linewidth]{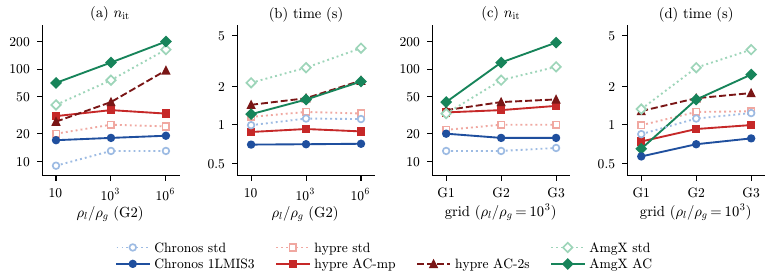}
\caption{\texttt{BubblyPipe} with about 4.2 million unknowns per \protect\xgpu: G1, G2, and G3 on 2, 7, and 16 \protect\xgpus, respectively. Density ratio (a, b) and mesh size (c, d) scaling.}
\label{fig:robust}
\end{figure}

Built with multipass interpolation or 2s-ei, the aggressive hierarchies of hypre and AmgX are about as light as ours, so the comparison largely reflects how accurate the aggressive levels are.
\Cref{fig:robust}a--b follow \texttt{BubblyPipe} as the density ratio grows on G2, and \cref{fig:robust}c--d as the grid is refined at $\rho_l/\rho_g = 10^3$.
Chronos keeps both its iterations and its time practically constant as the density ratio grows, with fewer iterations than any other aggressive configuration.
The AC-mp configuration of hypre also converges steadily but requires many more iterations, whereas AC-2s degrades sharply with the density ratio, and AmgX AC even more so, with both the ratio and the grid.
The standard configurations of Chronos and hypre are robust too, but with much heavier hierarchies.
Since the load per \xgpu~is constant, an ideal solver would also keep its time constant as the grid is refined.
The times of Chronos and hypre grow moderately, reflecting the parallel overhead of spreading the runs from one node to four, which \texttt{Pois7} also shows in \cref{fig:scaling}a.
In contrast, those of AmgX grow sharply, along with their iterations.
Energy minimisation thus keeps the aggressive level accurate, whereas interpolations composed of local formulas do not, as \cref{tab:longrange} anticipated on a single process.

\Cref{fig:times} shows where Chronos gains.
It does not win the setup, since multipass interpolation is cheap to build and makes hypre AC-mp somewhat faster to set up, but it wins the solution, which takes much longer with hypre AC-mp and AmgX AC.
The AC-2s configuration of hypre, in turn, is both much slower to set up and less robust.
Overall, Chronos is the fastest library on every \texttt{BubblyPipe} and \texttt{Aorta} problem, up to $1.3\times$ faster than the best hypre configuration, which, like Chronos, converges robustly on all of them.
AmgX converges on every \texttt{BubblyPipe} problem, with Chronos up to $3.4\times$ faster, whereas on \texttt{Aorta} its default settings need hundreds of iterations.


\subsection{Weak and strong scaling}\label{subsec:scaling}

For the weak scaling, we turn to \texttt{Pois7}, the 7-point discretisation of the Poisson equation on the unit cube with homogeneous Dirichlet conditions and a unit right-hand side, which isolates the parallel behaviour of the hierarchy from any difficulty in the coefficients.
Each process owns a sub-box of about 8 million unknowns, from $200^3$ unknowns on 1 \xgpu~to $800^3$ on 64 \xgpus.
For the strong scaling, we solve \texttt{BubblyPipe} G3 at $\rho_l/\rho_g = 10^6$ on 4 to 64 \xgpus, down to about 1 million unknowns per \xgpu.

\begin{figure}[tbp]
\centering
\includegraphics[width=\linewidth]{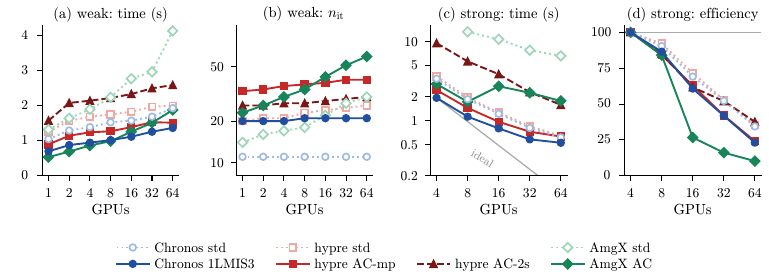}
\caption{(a, b) Weak scaling on \texttt{Pois7} with about 8 million unknowns per \protect\xgpu, and (c, d) strong scaling on \texttt{BubblyPipe} G3 at $\rho_l/\rho_g = 10^6$, with the parallel efficiency, in percentage, relative to 4 \protect\xgpus.
AmgX std runs out of memory on 4 \protect\xgpus.}
\label{fig:scaling}
\end{figure}

In the weak scaling of \cref{fig:scaling}a--b, the number of iterations of 1\xlmis3 remains flat up to 512 million unknowns, and it is faster than std at every size, with similar parallel efficiency.
For such an easy problem, the simple aggressive levels of AmgX need few iterations at small sizes, and their cheap setup makes AmgX AC the fastest library on up to 8 \xgpus.
Its iterations, however, more than double up to 64 \xgpus, so Chronos leads from 16 \xgpus~onward and, on 64 \xgpus, is $1.11\times$ faster than hypre and $1.37\times$ faster than AmgX.
Of the three libraries, hypre has the highest parallel efficiency, but it remains slower than Chronos at every size.

The weak scaling also probes the one gap that \cref{prop:lmis} leaves across processes, where two C-points may lie at distance 2 on either side of an interface.
On \texttt{Pois7}, whose strong links are all two-way, these are the only violations of independence, and they remain very rare, involving fewer than 1\% of the C-points across up to 64 \xgpus, with no noticeable effect on the coarsening or the iterations.
Likewise, the selection rounds and their cost hardly change with the number of \xgpus, and the deeper halo of DPLS adds little to the setup.

In the strong scaling of \cref{fig:scaling}c--d, 1\xlmis3 is the fastest configuration at every \xgpu~count, with a constant number of iterations.
Its speed-up is similar to that of hypre AC-mp and somewhat lower than that of the standard configurations, as expected for lighter hierarchies, which leave less work to each \xgpu.
Nevertheless, on 64 \xgpus, it remains $1.17\times$ faster than std and $1.20\times$ faster than the best hypre configuration, whereas the number of AmgX iterations increases sharply beyond 8 \xgpus.

%% file: 5_Concl.tex
Aggressive coarsening reduces the setup and application costs of Algebraic Multigrid (AMG) by selecting far fewer coarse unknowns, resulting in smaller levels and a lighter hierarchy.
However, the increased distance between fine and coarse unknowns makes accurate interpolation more challenging, potentially compromising convergence and offsetting these savings.
This work has addressed this trade-off by introducing a GPU-friendly aggressive coarsening framework for classical AMG that combines an efficient coarse node selection with accurate yet sparse long-range interpolations.

The proposed Labelled Modified Independent Set (LMIS) extends the Parallel Modified Independent Set (PMIS) algorithm to achieve more aggressive coarsening while maintaining a bounded distance between fine and coarse unknowns.
By combining labels with a local distance-2 test, LMIS avoids sparse general matrix-matrix multiplications and requires only a single depth-1 halo exchange per round, making it particularly suitable for distributed GPU implementations.
The resulting coarse spaces are paired with a prolongation that combines Dynamic Pattern Least Squares (DPLS) interpolations and Energy Minimisation (EMIN), together providing the required reach and accuracy.
Beyond its numerical advantages, the resulting prolongation is sparse without truncation, and its construction relies on sparse-matrix operations that map efficiently onto GPUs.

Numerical experiments on multiphase flow and biomedical problems demonstrate that the proposed framework substantially reduces AMG setup costs without compromising its fast convergence.
On the one hand, a single aggressive level shortens the Chronos setup by up to 47\% and reduces peak memory consumption by up to $1.7\times$.
On the other, the number of PCG iterations remains practically independent of both the density ratio and the mesh size.
Remarkably, in multiphase flows, robustness with respect to the density ratio comes from LMIS and DPLS+EMIN following the directed strong dependences, so that almost all the unknowns of each bubble are interpolated from coarse unknowns within the same bubble.
Overall, the cheaper V-cycles offset the few additional iterations, and the shorter setup makes Chronos up to $1.7\times$ faster than its standard configuration.

The resulting solver also compares favourably with existing GPU implementations of classical AMG.
Chronos is up to $1.3\times$ faster than the best hypre configuration, which also converges robustly on every problem.
Conversely, AmgX~\cite{amgx} suffers on harder problems, with Chronos up to $3.4\times$ faster, and the gap widening as the density ratio or mesh refinement increases.
Finally, experiments on up to 64 GPUs confirm that aggressive coarsening does not significantly compromise scalability: the iteration count remains stable in weak scaling up to 512 million unknowns, and in strong scaling, Chronos is the fastest configuration at every GPU count.

Future work will extend the proposed framework to systems of PDEs, such as linear elasticity, where multidimensional near-null spaces must be accurately represented.
In this setting, LMIS can provide the aggressive coarse node selection, while DPLS+EMIN can construct prolongations that exactly preserve the near-null space.
This would extend the benefits of aggressive coarsening to a broader class of challenging applications.